\documentclass[a4paper,11pt,twoside]{amsart}
\usepackage[a4paper,inner=3cm,outer=3cm,top=4cm,bottom=4cm,pdftex]{geometry}
\usepackage{amsfonts}
\usepackage{amssymb}
\usepackage{mathtools}
\usepackage{xurl}
\usepackage{mathrsfs}
\usepackage{hyperref}

\newtheorem{theorem}{Theorem}[section]
\newtheorem{lemma}[theorem]{Lemma}
\newtheorem{corollary}[theorem]{Corollary}
\newtheorem{proposition}[theorem]{Proposition}
\theoremstyle{definition}

\let\oldpmod\pmod
\renewcommand{\pmod}[1]{\hspace{-0.12cm}\oldpmod {#1}}

\numberwithin{equation}{section}

\theoremstyle{remark}
\newtheorem{remark}[theorem]{Remark}

\title{Totient Values in Short Intervals}
\author{Alexia Ascott}
\address{Department of Mathematics, University of Manchester, Manchester M13 9PL, UK}
\email{alexia.ascott@postgrad.manchester.ac.uk}

\author{Joni Ter\"av\"ainen}
\address{Department of Pure Mathematics and Mathematical Statistics, University of Cambridge, Cambridge CB3 0WB, UK}
\email{joni.p.teravainen@gmail.com}

\begin{document}

\begin{abstract}
We show that there is a constant $C>0$ such that, for every large $X$, the interval $[X,X+X^{1/2}(\log X)^C]$ contains a totient value (an integer that belongs to the image of the Euler totient function). This resolves a problem posed by Igor Shparlinski and gives unconditionally a gap length as small as what is known under the Riemann hypothesis about gaps between primes, apart from the power of logarithm. We in fact give a lower bound for the number of totient values of $X^{\eta}$-smooth arguments in intervals $[X,X+X^{1/2}(\log X)^{O_{\eta}(1)}]$, going beyond immediate consequences of the Riemann hypothesis.

For the proof, we combine the Matom\"aki--Radziwi\l{}\l{} method with Chen's sieve and a pointwise estimate for the Dirichlet polynomial of the \emph{shifted} primes that we establish.
\end{abstract}
\maketitle
\section{Introduction}

In this paper we study the distribution of the set of totient values 
$$\mathscr{V}\coloneqq \{\phi(n)\colon n \in \mathbb{N}\}$$
in short intervals, where $\phi$ is the Euler totient function. We refer the reader to Ford's work~\cite{ford} and the references therein for various results about the distribution of $\mathscr{V}$. 

Given that $p-1=\phi(p)$ is a totient value for any prime $p$, any result about the existence of primes in all intervals of the form $[X,X+H(X)]$ extends to totient values in such intervals. For the primes, the best published currently result is due to Baker--Harman--Pintz~\cite{baker}, who showed that $H(X)=X^{0.525}$ is admissible for all large $X$. A problem due to Igor Shparlinski~\cite[Problem 56]{shparlinski} asks whether one can find totient values on significantly shorter intervals than on which one can unconditionally find primes. In this paper, we resolve that problem by proving the following result.

\begin{corollary} \label{cor:tv}
Let $C>0$ be a sufficiently large constant. Then, for all sufficiently large $X$, there exists at least one totient value in $[X,X + X^{1/2}(\log X)^C]$.
\end{corollary}

This gives (unconditionally) a result essentially as strong as what is known under the Riemann hypothesis about gaps between primes, for which one can take $C=1$ by the work of Carneiro, Milinovich and Soundararajan~\cite{carneiro} (or by the classical result of Cram\'er~\cite{cramer} if one allows enlarging the interval length by a multiplicative constant). We also remark that Ford~\cite{ford} proved an estimate of the correct order of magnitude for totient values in intervals $[X,X+X^{0.525}]$.

We in fact prove a result stronger than Corollary~\ref{cor:tv} that provides a lower bound for the number of totient values at $X^{\eta}$-smooth arguments (so, in particular, the totient value itself is $X^{\eta}$-smooth). For this purpose, we define
\begin{align*}
\mathscr{V}_{\eta}(X)\coloneqq \{\phi(n)\colon \mu^2(n)=1,\,\,P^{+}(n)\leq X^{\eta}\}. 
\end{align*}

\begin{theorem}\label{thm:main} For every $\eta\in (0,1]$, there is an integer $L=L(\eta)\geq 1$ and a constant $C=C(\eta)>1$ such that for any $H\in [X^{1/2}(\log X)^C,X]$ we have
\begin{align*}
|\mathscr{V}_{\eta}(X)\cap [X,X+H]|\gg_{\eta}  \frac{H}{(\log X)^{L}} 
\end{align*}
for all large enough $X$.
\end{theorem}
Taking $\eta=1$ implies Corollary~\ref{cor:tv}. The lower bound is optimal apart from the value of the exponent $L$.

\begin{remark}
If one assumes the Riemann hypothesis, a natural way to produce totients in short intervals is to consider numbers of the form $n=m(p-1)$ where $p\geq 3$ is a prime and $m=\phi(a)$ is a totient value. For $n$ to lie in $[X,X+H]$, we need $p\in [X/m+1,(X+H)/m+1]$, and we know that this interval contains primes when $H\geq (Xm)^{1/2}\log(X/m)$ and $X$ is large. Now, if $ap$ is required to be $X^{\eta}$-smooth, then $m\geq X^{1-\eta}$, so $H\gg X^{1-\eta/2}$. Hence, the Riemann hypothesis does not seem to directly yield the existence of totient values at $X^{\eta}$-smooth arguments for intervals whose length is close to square root.     
\end{remark}

\subsection{Proof outline}

To prove Theorem \ref{thm:main}, we restrict to totient values of the form
\begin{align}\label{eq:pi}
(p_1-1)\cdots (p_k-1)    
\end{align}
with $p_i$ distinct odd primes in $[2,X^{\eta}]$. We then apply the Matom\"aki--Radziwi\l{}\l{} method~\cite{mroriginal} to count the integers~\eqref{eq:pi} in short intervals. This has similarities with counting almost primes $p_1\cdots p_k$ in short intervals (as done e.g. in~\cite{teravainen},~\cite{goudout},~\cite{MT}), but one needs to take into account various subtleties to do with the non-uniqueness of factorisation of products of shifted primes and the need for somewhat different Dirichlet polynomial estimates. For these reasons, we need two additional ingredients:
\begin{enumerate}
    \item A pointwise bound for the shifted Dirichlet polynomial $\sum_{P<p\leq 2P}(p-1)^{it}$.

    \item A restriction to $p_i$ (for $i\neq 2$) being \emph{almost Sophie Germain primes} (primes $p$ such that $(p-1)/2$ has at most two prime factors), using Chen's sieve.
\end{enumerate}

We remark that if one just wanted the existence of totient values in $[X,X+X^{1/2+\varepsilon}]$ instead of $[X,X+X^{1/2}(\log X)^{C}]$, only ingredient (1) would be needed\footnote{For this weaker result, without smoothness or shorter intervals, the proof would in fact work with $k=3$ factors, with $p_1$ of size $X^{\varepsilon/2}$ and $p_2,p_3$ of size $X^{1/2-\varepsilon/4}$. We leave the details to the interested reader.}. Ingredient (2) allows us to lower the length of the intervals.

Ingredient (1) is proved in Section~\ref{sec:p-1}. For small $t$, we can relate the sum to the familiar sum $\sum_{P<n\leq 2P}\Lambda(n)n^{it}$, but for large $t$ a different argument is needed. Indeed, for large $t$ we use Vaughan's identity to decompose the sum $\sum_{P<n\leq 2P}\Lambda(n)(n-1)^{it}$ into Type I and II sums and then use Cauchy--Schwarz and exponential sum bounds of Vinogradov type. 

Ingredient (2) is a consequence of Chen's sieve method. The purpose of this restriction is to ensure that the Dirichlet polynomial $\sum_{P_1<p_1\leq 2P_1}(p_1-1)^{it}$ (corresponding to the smallest prime factor $p_1$, which is taken to be of size $(\log X)^{B}$ for some $B=B(\eta)$), has a good large value bound. If $p_1-1$ was allowed to have too many large prime factors, large value estimates based on taking high moments would be problematic. Similarly, the mean squares of the polynomials corresponding to (products of) $p_i-1$ are under control by the almost Sophie Germain assumption. Crucially, $p_2$ is kept as a free prime variable so that ingredient (1) may be applied to one of the polynomials.

\subsection{Acknowledgements}

This work is the outcome of the Cambridge Summer Research In Mathematics (SRIM) program 2025 and Philippa Fawcett Internship Programme 2025, where AA was supervised by JT. The authors thank SRIM for making this work possible. The authors would also like to thank Igor Shparlinski for mentioning the problem to JT.

\subsection{AI acknowledgment}

The only use of AI in this work was for literature searches; no AI was used for writing this paper or contributing to the proofs in it.

\subsection{Notation}

The letter $p$ will always denote a prime. The quantity $\eta>0$ is always small and fixed.

As usual, $\phi, \mu, \Lambda, \tau, \omega$ are the totient, M\"obius, von Mangoldt, divisor, and number of distinct prime divisor functions. We denote by $P^{-}(n)$ and $P^{+}(n)$ the smallest and largest prime factors of $n$, respectively.

We use $[k]$ to denote $\{1,\ldots, k\}$. We use the usual Landau and Vinogradov asymptotic notation $o(\cdot)$, $O(\cdot)$ and $\ll$, $\gg$.

We often use the same capital letter for a Dirichlet polynomial and its length, so that for example
$$P(s)=\sum_{P<p\leq 2P}(p-1)^{-s}.$$

\section{Bounding Dirichlet polynomials supported on shifted primes}\label{sec:p-1}

The following proposition gives us a bound for
\[
\sum _{P' \leq n \leq 2P} \Lambda(n)(n-1)^{-it} ,
\]
where $P \leq P' \leq 2P$ and $t$ is of polynomial size in
$P$. This will later be used to obtain a bound for $P_1(1 + it)$ for $t$ in this range by using partial summation.

\begin{proposition} \label{prop:bigtbound}
Let $t\in \mathbb{R}$, $\epsilon\in (0,1/2)$, and $P\geq \max\{3,|t|^{\epsilon}\}$. Then, for some absolute constant $c_0>0$, we have
\begin{align}\label{eq:bigt}
\sup_{P'\in [P,2P]}\left|\sum _{P' \leq n \leq 2P} \Lambda(n)(n-1)^{-it} \right| \ll_{\epsilon} P\exp\left(-c_0\frac{(\log P)^{1/3}}{(\log \log P)^{1/3}}\right)+\frac{P}{|t|+1}.
\end{align}
\end{proposition}

For the proof we need the following exponential sum estimate coming from Vinogradov's method.

\begin{lemma}\label{le:exp} Let $M\geq 2$ and $F>0$. Let $f\colon [M,2M]\to \mathbb{R}$ be a smooth function satisfying
\begin{align*}
100^{-j^3}F\leq \frac{x^j}{j!}|f^{(j)}(x)|\leq 100^{j^3}F   \end{align*}
for all $x\in [M,2M]$ and all integers $j\geq 1$. Then, for some absolute constant $c_0>0$, we have
\begin{align}\label{eq:expsum}
\sup_{M\leq a\leq b\leq 2M}\left|\sum_{n\in [a,b]}e(f(n))\right| \ll  M^{1-c_0((\log M)/(\log(2F)))^2}+M/F. 
\end{align}
\end{lemma}

\begin{proof}
We may assume that $F\geq 2$ as otherwise the bound is trivial. Let $\alpha=100$ to match the notation in~\cite[Chapter 8]{ik}. For $F\geq M^4$, the estimate~\eqref{eq:expsum} is precisely the Vinogradov-type estimate of~\cite[Theorem 8.25]{ik} (with the second term in~\eqref{eq:expsum} unnecessary). For $M/(2\alpha)\leq F<M^4$, we can instead use the van der Corput-type estimate of~\cite[Corollary 8.6]{ik} (applied with $2\alpha F\geq M$ in place of $F$). Finally, for $F<M/(2\alpha)$ we have $(2\alpha)^{-1}F/M\leq |f'(x)|\leq 1/2$ for all $x\in [M,2M]$, so we may use the Kusmin--Landau lemma~\cite[Part I, Theorem 6.7]{tenenbaum}, which gives a bound of $\ll \alpha M/F$.
\end{proof}

\begin{proof}[Proof of Proposition~\ref{prop:bigtbound}]
Let $P'$ be chosen to maximise the left-hand side of~\eqref{eq:bigt}. We may assume that $|t|\geq 100$ as otherwise the claim is trivial by the prime number theorem and the triangle inequality.

\textbf{Case $|t|\leq P\exp(3c_0((\log P)/(\log \log P))^{1/3})$:} Then by partial summation
\begin{align*}
\left|\sum_{P'\leq n\leq 2P}\Lambda(n)(n-1)^{-it}\right|&\ll \left(1+\frac{|t|}{P}\right) \left|\sum_{P''\leq n\leq 2P}\Lambda(n)n^{-it}\right|\\
&\ll \exp\left(3c_0\frac{(\log P)^{1/3}}{(\log \log P)^{1/3}}\right)\left|\sum_{P''\leq n\leq 2P}\Lambda(n)n^{-it}\right|
\end{align*}
for some $P''\in [P',2P]$. Now the claim follows from the standard bound
\begin{align*}
\left|\sum_{P''\leq n\leq P}\Lambda(n)n^{-it}\right|\ll P\exp\left(-c\frac{(\log P)^{1/3}}{(\log \log P)^{1/3}}\right)+\frac{P}{|t|+1},    
\end{align*}
proved using Perron's formula and the Vinogradov--Korobov zero-free region, by taking $c_0$ small enough in terms of $c$.

\textbf{Case $|t|>P\exp(3c_0((\log P)/(\log \log P))^{1/3})$:}

Using Vaughan's identity~\cite[Proposition 13.4]{ik} with $U=V=P^{1/4}$, we have
\[
\sum _{P' \leq n \leq 2P} \Lambda(n)(n-1)^{-it}=\sum_{j=1}^3S_j,
\]
where 
$S_j=\sum _{P' \leq n \leq 2P} c_j(n)(n-1)^{-it} $ with
\begin{align*}
c_1(n)&=-\sum_{\substack{ab=n\\a\leq P^{1/2}}}\ \sum_{\substack{cd=a\\c\leq P^{1/4}, d\leq P^{1/4}}}\mu (c)\Lambda(d),\\
c_2(n)&=\sum_{\substack{ab=n \\a\leq P^{1/4}}}\mu(a)\thinspace \log b, \\
c_3(n)&=-\sum_{\substack{ab=n\\  a>P^{1/4}, b>P^{1/4}}} \Lambda(a) \sum_{\substack{c\mid b \\ c\leq P^{1/4}}}\mu (c).
\end{align*}

\textbf{Type I sums:} Since $\sum_{a=cd}\Lambda(d)=\log a$ and 
$$\log b=\int_{1}^{2P}1_{u\leq b}\,\frac{\textnormal{d}u}{u},$$ exchanging the order of summation and integration we conclude that 
\begin{align}\label{eq:S12}
\max\{|S_1|, |S_2|\}\ll (\log P)\left|\sum_{\substack{P'\leq ab\leq 2P\\ a\leq P^{1/2}\\ b\geq  u}}\alpha(a)(ab-1)^{it} \right|   
\end{align}
for some $1$-bounded $\alpha\colon \mathbb{N}\to \mathbb{C}$ and some $u\leq 2P$. 

For bounding the right-hand side of~\eqref{eq:S12}, we take $f(x)=\frac{t}{2\pi}\log(ax-1)$, $F = |t|/2\pi$ and $\alpha = 10$ in Lemma~\ref{le:exp}. We then obtain, for some constant $c_0>0$, the bound 
\begin{align}
    \left |\sum _{P'/a\leq b \leq 2P/a}(ab-1)^{-it}\right | &\ll (P/a)^{1-c_0((\log(P/a))/(\log(2F))^2}+P/(a|t|), \label{eq:ikbound1}
\end{align}
Since $(\log(P/a))/(\log(2F))\geq (\log P)/(2\log |t|)\geq \epsilon/2$ for $1\leq a\leq P^{1/2}$,  we have 
\begin{align*}
\max\{|S_1|, |S_2|\}\ll (\log P)\sum_{a\leq P^{1/2}}\left((P/a)^{1-c_0(\epsilon/2)^2}+P/(a|t|)\right) \ll_{\epsilon} P^{1-c_0\epsilon^2/12}+\frac{P(\log P)^2}{|t|},   
\end{align*}
where we absorbed a factor of $\log P$ into a small power of $P$. Since $|t|>P$, the second term on the right can be removed.

\textbf{Type II sums:} Since $\sum_{c\mid b,\, c\leq P^{1/4}}|\mu(c)|\leq \tau (b)$ and 
$$\sum_{n\leq Z}(\tau(n)+\Lambda(n))^2\ll Z(\log Z)^3$$
for $Z\geq 2$, we  have by dyadic decomposition
\begin{align}\label{eq:S3}
|S_3|\ll (\log P)\cdot (\log P)^{3}\left|\sum_{\substack{P'\leq bc\leq 2P}}\beta(b)\gamma(c)(bc-1)^{it}\right|
\end{align}
for some $\beta\colon \mathbb{N}\to \mathbb{C}$ and $\gamma\colon \mathbb{N}\to \mathbb{C}$, with  $\sum_{c\leq Z}|\beta(c)|^2\ll Z$, $\sum_{c\leq Z}|\gamma(c)|^2\ll Z$ for all $Z\geq 1$, and with $\textnormal{supp}(\beta)\subset (M,2M],\, \textnormal{supp}(\gamma)\in (P^{1/4},P]$ for some 
$$M\in [P^{1/4},P^{1/2}].$$

We then bound the right-hand side of~\eqref{eq:S3}. By the triangle inequality and Cauchy--Schwarz, we have
\begin{align*}
|S_3|^2\ll (\log P)^{8}M\sum_{M<b\leq 2M}\left|\sum_{P'/b\leq c\leq 2P/b}\gamma(c)(bc-1)^{it}\right|^2.     
\end{align*}
Opening the square, the sum here is
\begin{align*}
\ll \sum_{P'/(2M)\leq c,c'\leq 2P/M}|\gamma(c)| |\gamma(c')|\left|\sum_{\substack{M<b\leq 2M\\ P'/c\leq b\leq 2P/c\\ P'/c'\leq b\leq 2P/c'}}(bc-1)^{-it}(bc'-1)^{it}\right|\eqqcolon \Sigma_1+\Sigma_2,    
\end{align*}
where $\Sigma_1$ is the contribution of the terms with $c=c'$ and $\Sigma_2$ is the contribution of the rest of the terms. By the $\ell^2$ bound on $\gamma$, we have
\begin{align*}
|\Sigma_1|\ll \frac{P}{M}\cdot M=P.    
\end{align*}

To bound $\Sigma_2$, we apply Lemma~\ref{le:exp} with $f(x)=\frac{|t|}{2\pi}(\log(cx-1)-\log(c'x-1))$, $F = \frac{|t|}{2\pi M}|\frac{1}{c} - \frac{1}{c'}|$ and $\alpha = 10$. We have $(\log M)/(\log(2F))\geq (\log M)/(\log |t|)\geq \epsilon/4$, so we get
\begin{align*}
|\Sigma_2|&\ll \sum_{\substack{P'/(2M)\leq c,c'\leq 2P/M\\ c\neq c'}}|\gamma(c)||\gamma(c')| \left(M^{1-c_0(\epsilon/4)^2}+\frac{M^2}{|t||1/c-1/c'|}\right)\\
&\ll M^{1-c_0(\epsilon/4)^2}\sum_{\substack{P'/(2M)\leq c,c'\leq 2P/M\\ c\neq c'}}|\gamma(c)||\gamma(c')|+\frac{P^2}{|t|}\sum_{\substack{P'/(2M)\leq c,c'\leq 2P/M\\ c\neq c'}}\frac{|\gamma(c)||\gamma(c')|}{|c-c'|}\\
&\ll P^2M^{-1-c_0(\epsilon/4)^2}+\frac{P^3}{M|t|}\log P,
\end{align*}
where we used the inequality $|\gamma(c)||\gamma(c')|\leq (|\gamma(c)|^2+|\gamma(c')|^2)/2$, the $\ell^2$-boundedness of $\gamma$, and the estimate $\sum_{k\leq 2P/M}1/k\ll \log P$.

By absorbing powers of $\log P$ into powers of $M$, we now conclude that
\begin{align*}
|S_3|\ll (\log P)^8\left(PM^{-c_0(\epsilon/2)^2/3}+((P^3\log P)/|t|)^{1/2}\right)\ll P^{1-c_0(\epsilon/2)^2/12}+(P^{3/2}(\log P)^{1/2})/|t|^{1/2}.  
\end{align*}
Since $|t|>P\exp(3c_0(\log P)^{1/3}/(\log \log P)^{1/3})$, we obtain the desired bound.
\end{proof}

Now that we have bounds for $\sum _{P' \leq n \leq 2P_1}\Lambda(n) (n-1)^{-it}$, we can use these to bound the prime Dirichlet polynomial $P(1 + it)$.

\begin{corollary} \label{corollary:p1bound}
Let $P \geq 3$, $0 < \epsilon < 1/2$, and $A\geq 10$. Also let $(\log P)^{A}\leq |t|\leq P^{1/\varepsilon}$. Then we have
\[
\left|\sum_{P\leq p\leq 2P}(p-1)^{-1-it}\right| \ll_{\epsilon, A}
(\log P)^{-A/3} .
\]
\end{corollary}

\begin{proof} By partial summation we have
\[
\left|\sum_{\substack{P\leq n\leq 2P \\ n+1 \in \mathbb{P}}} \frac{1}{n^{1+it}}\right| \ll \frac{1}{P \log P}\left| \sum _{P' \leq n \leq 2P} \Lambda(n)(n-1)^{-it}  \right| + \frac{1}{P^{1/2}\log P}
\]
for some $P \leq P' \leq 2P$, so the claim follows from Proposition~\ref{prop:bigtbound}.
\end{proof}

\section{Reduction to a short interval estimate}

We define the set of almost Sophie Germain primes at scale $X$ by
\begin{align*}
\mathscr{P}(X)=\left\{p\in \mathbb{P}\cap [X,2X],\,  p\equiv 3\pmod 4,\,\, \mu^2\left(\frac{p-1}{2}\right)=1,\,\, \omega\left(\frac{p-1}{2}\right)\leq 2,\,\, P^{-}\left(\frac{p-1}{2}\right)>X^{1/10}\right\}.    
\end{align*}
By Chen's theorem in the generalised form of~\cite[Theorem 25.11]{cribro}, we have
\begin{align}\label{eq:Chen}
|\mathscr{P}(X)|\gg \frac{X}{(\log X)^2}    
\end{align}
for all large enough $X$, since the condition $p\equiv 3\pmod 4$ is immediate from $P^{-}((p-1)/2)>X^{1/10}$ and since inserting the condition $\mu^2((p-1)/2)=1$ removes at most $O(X^{1/2})$ primes $p$. 

We may assume without loss of generality that $\eta\leq 1/10$. From now, on let $k, B, C$ be fixed as\footnote{We remark that most of the constant choices from now on have substantial room, and the important point to keep in mind is simply the hierarchy between the parameters.} 
\begin{align*}
k=2\lceil \eta^{-1}\rceil+1,\qquad  B=2000k\eta^{-1},\qquad C=1000B.
\end{align*}

We consider the averaged counts
\begin{align*}
S_{P_1,\ldots, P_k}(H)=\frac{1}{H}\sum_{\substack{p_i\in \mathscr{P}(P_i) \textnormal{ for } i\in [k]\setminus \{2\}\\ p_2\in [P_2/K,KP_2]\cap \mathbb{P}\\(p_1-1)\cdots (p_k-1)\in [X,X+H]}}1,
\end{align*}
where $K=K(k)$ is large enough and
\begin{align*}
(P_1,\ldots, P_k)&\in \mathscr{A}_{\eta},\\
\mathscr{A}_{\eta}\coloneqq &\Big\{(P_1,\ldots, P_k)\in (2^{\mathbb{N}})^k\colon (\log X)^{B/2}\leq P_1\leq (\log X)^{B},\, P_i\in [X^{\eta/4},X^{\eta}/2]\,\forall i\in [k]\setminus\{1\},\\
&\qquad  P_i\,\, \textnormal{distinct},\, P_1P_2\cdots P_k\in [X/2^k,2^kX],\quad P_2\cdots P_{(k+1)/2}\in [X^{1/2},X^{1/2}(\log X)^{C/2}]\Big\},
\end{align*}
with $2^{\mathbb{N}}$ denoting the set of powers of two with positive exponent. 

Note that $\prod_{i\in [k]\setminus \{2\}}(p_i-1)\leq X^{1-\eta/4}$ for any primes $p_i$ counted by $S_{P_1,\ldots, P_k}(H)$. Let 
$$H_1=X^{1-\eta/20}$$
be the interval length to which we compare the short interval count $S_{P_1,\ldots P_k}(H)$. From the prime number theorem in short intervals, the lower bound~\eqref{eq:Chen}, and the fact that $[P_2/K,KP_2]$ contains $[X/(2^k\prod_{i\neq 2}P_i),\,  X/\prod_{i\neq 2}P_i]$ (since $K$ is large in terms of $k$), we have 
\begin{align}\begin{aligned}\label{eq:H1}
S_{p_1,\ldots, P_k}(H_1)&=\frac{1}{H_1}\sum_{p_i\in \mathscr{P}(P_i) \textnormal{ for } i\in [k]\setminus \{2\}}\,\,\sum_{p_2\in [1+X/\prod_{i\in [k]\setminus \{2\}}(p_i-1),\, 1+(X+H_1)/\prod_{i\in [k]\setminus \{2\}}(p_i-1)]\cap \mathbb{P}}1\\
&\gg_k \sum_{p_i\in \mathscr{P}(P_i) \textnormal{ for } i\in [k]\setminus \{2\}}\frac{1}{(p_1-1)(p_3-1)\cdots (p_k-1)\log X}\\
&\gg \frac{1}{(\log X)^{2k-1}(\log \log X)^2}.
\end{aligned}
\end{align}

Our main claim is the following short interval comparison.

\begin{proposition}\label{prop:compare}
Let $X\geq 3$ and $\eta>0$. Let $k\geq 3$ be large enough in terms of $\eta$. Let $H_1=X^{1-\eta/20}$ and $H\in [X^{1/2}(\log X)^{C}, H_1]$. Then we have
\begin{align*}
\left|S_{P_1,\ldots, P_k}(H)-S_{P_1,\ldots, P_k}(H_1)\right|=o\left(\frac{1}{(\log X)^{2k-1}(\log \log X)^2}\right)    
\end{align*}
for all $(P_1,\ldots, P_k)\in \mathscr{A}_{\eta}$.
\end{proposition}

Before proving this proposition, we deduce Theorem~\ref{thm:main} from it. For this deduction we only need one choice of scales from $\mathscr{A}_{\eta}$, but we have chosen to present Proposition~\ref{prop:compare} for any scales from this set to illustrate the flexibility of the method.

\begin{proof}[Proof of Theorem~\ref{thm:main} assuming Proposition~\ref{prop:compare}] We may assume $H\leq H_1$, since if $H>H_1$ we may split $[X,X+H]$ into intervals of length in $[H_1/10,H_1/2]$ and apply the estimate for these.

Fix some $(P_1,\ldots, P_k)\in \mathscr{A}_{\eta}$.
By utilising~\eqref{eq:H1} and applying Proposition~\ref{prop:compare}, we see that
\begin{align}\label{eq:Rv}
\sum_{v\in \mathscr{V}_{\eta}(X)\cap [X,X+H]}R(v)\gg_{\eta} \frac{H}{(\log X)^{2k-1}(\log \log X)^2},    
\end{align}
where 
\begin{align*}
R(v)=\sum_{\substack{v=(p_1-1)\cdots (p_k-1)\\ p_i\in \mathscr{P}(P_i) \textnormal{ for } i\in [k]\setminus \{2\}\\ p_2\in [P_2,2P_2]}}1.    
\end{align*}
Note that since each $(p_i-1)/2$ with $i>2$ is $X^{\eta/40}$-rough, there are at most $O_k(1)$ ways to choose $p_i-1$ for $i\in [k]\setminus \{1,2\}$ in the factorisation $v=(p_1-1)\cdots (p_k-1)$. Note then that once $p_i$ for $i\in [k]\setminus \{2\}$ are determined, also $p_2$ is determined. Since $(p_1-1)/2$ has at most two prime factors, both of which must lie in the interval $J=[(\log X)^{B/{20}}, (\log X)^{B}]$, we conclude that
\begin{align*}
R(v)\ll_{k} (1+\omega_{J}(v))^2,    
\end{align*}
where $\omega_J(v)$ denotes the number of prime factors of $v$ from the interval $J$. 

We claim that 
\begin{align}\label{eq:omega}
\omega_J(v)\leq \log \log X \textnormal{ for all but } \ll H/(\log X)^{10k} \textnormal{ integers } v\in [X,X+H].
\end{align}
Indeed, by Rankin's trick and Shiu's bound~\cite{Shiu}, for any integer $j\geq 1$ we have
\begin{align*}
\sum_{v\in [X,X+H]}1_{\omega_J(v)>\log \log X}&\leq e^{-j\log \log X} \sum_{v\in [X,X+H]}e^{j\omega_{J}(v)}\\
&\ll_j (\log X)^{-j}\cdot H(\log X)\prod_{p\in J}\left(1+\frac{e^j}{p}\right)\prod_{p\in [1,X]\setminus J}\left(1-\frac{1}{p}\right)\\
&\ll_{B,j} H(\log X)^{-j}(\log \log \log X)^{e^j},   
\end{align*}
and taking $j=10k+1$ gives~\eqref{eq:omega}. Now, by~\eqref{eq:Rv} and the simple bound $R(v)\ll_k \omega(v)^2\ll (\log X)^2$, we conclude from~\eqref{eq:Rv} that 
\begin{align*}
\sum_{v\in \mathscr{V}_{\eta}(X)\cap [X,X+H]}1\gg \frac{H}{(\log X)^{2k-1}(\log \log X)^2},    
\end{align*}
as desired.
\end{proof}

\section{Proof of the short interval estimate}

\begin{proof}[Proof of Proposition~\ref{prop:compare}] Throughout, let $(P_1,\ldots,  P_k)\in \mathscr{A}_{\eta}$. For brevity, define
\begin{align*}
\mathcal{A}(P_1,\ldots, P_k)=\{(p_1,\ldots, p_k)\colon p_i\in \mathscr{P}(P_i) \textnormal{ for } i\in [k]\setminus \{2\},\,p_2\in [P_2,2P_2]\cap \mathbb{P}\}.    
\end{align*}
Let
\begin{align*}
c_n=\sum_{\substack{n=(p_1-1)\cdots (p_k-1)\\ (p_1,\ldots, p_k)\in \mathcal{A}(P_1,\ldots, P_k)}}1. \end{align*}
Note that $c_n\ll_k \omega(n)^2\ll (\log X)^2$, so by Perron's formula (in the form of~\cite[Corollary 5.3]{mv}) it suffices to show that
\begin{align}\label{eq:Ap}
 \int_{T_0}^{T}\left|\sum_{(p_1,\ldots, p_k)\in \mathcal{A}(p_1,\ldots, P_k)}(p_1-1)^{-1-it}\cdots (p_k-1)^{-1-it}\right|\, \textnormal{d}t\ll \frac{1}{(\log X)^{3k}},   
\end{align}
say, where
\begin{align*}
T_0=X^{\eta/100},\qquad T=X^{1/2}(\log X)^{-C+10k}\leq X^{1/2}(\log X)^{-9C/10}.    
\end{align*}
By the fact that $P_1\cdots P_{(k+1)/2}\in [X^{1/2},X^{1/2}(\log X)^{C/2}]$ for $(P_1,\ldots, P_k)\in \mathscr{A}_{\eta}$, we can reduce~\eqref{eq:Ap} to
\begin{align}\label{eq:I}
 \mathcal{I}\coloneqq \int_{T_0}^{T}|P_1(1+it)||P_2(1+it)||M(1+it)| |N(1+it)|\, \textnormal{d}t\ll (\log X)^{-3k},   
\end{align}
where
\begin{align*}
P_1(s)=\sum_{p\in \mathscr{P}(P_1)}(p_1-1)^{-s},\qquad P_2(s)=\sum_{p_2\in [P_2,2P_2]\cap \mathbb{P}} (p_2-1)^{-s}
\end{align*}
and 
\begin{align*}
M(s)&=\sum_{M\leq m\leq 2^{k/2}M}a_mm^{-s},\qquad N(s)=\sum_{N\leq n\leq 2^{k/2}N}b_nn^{-s},\\
&\qquad
P_2\cdot M,N\in [X^{1/2}(\log X)^{-C/2-B},\, X^{1/2}(\log X)^{C/2+B}],
\end{align*}
where $|a_m|, |b_m|\ll 1$ and $a_m, b_m$ are supported on integers with at most $4k$ prime factors, counting with multiplicities. By the choice of $B$ and $C$, we in particular have
\begin{align*}
P_2\cdot M,N\in [X^{1/2}(\log X)^{-2C/3},X^{1/2}(\log X)^{2C/3}].    
\end{align*}

We split the integral as
\begin{align*}
\mathcal{I}=\mathcal{I}_1+\mathcal{I}_2,    
\end{align*}
where $\mathcal{I}_2$ corresponds to the integral over
\begin{align*}
\mathcal{U}\coloneqq \{t\in [T_0,T]\colon |P_1(1+it)|\geq P_1^{-\eta/100}\}   
\end{align*}
and $\mathcal{I}_1$ corresponds to the integral over $[T_0,T]\setminus \mathcal{U}$.

To bound the integral $\mathcal{I}_1$, we bound $P_1(1+it)$ pointwise and apply the Cauchy--Schwarz inequality and the mean value theorem (see e.g.~\cite[Theorem 9.1]{ik}) to $P_2(1+it)M(1+it)$ and $N(1+it)$ to obtain
\begin{align*}
|\mathcal{I}_1|&\ll P_1^{-\eta/100}\left(\int_{T_0}^{T}|P_2M(1+it)|^2\, \textnormal{d}t\right)^{1/2}\left(\int_{T_0}^{T}|N(1+it)|^2\, \textnormal{d}t\right)^{1/2}\\
&\ll P_1^{-\eta/100}\left(\frac{T+P_2M}{P_2M}\right)^{1/2}\left(\frac{T+N}{N}\right)^{1/2}\\
&\ll (\log X)^{-10k},
\end{align*}
say, since $B\eta/100\geq 20k$.

Let $\mathcal{T}$ be any well-spaced subset of $\mathcal{U}$, so $t,t'\in \mathcal{T}$ with $t\neq t'$ implies $|t-t'|\geq 1$.
By the discrete mean value theorem for Dirichlet polynomials (see e.g.~\cite[Theorem 9.4]{ik}) and the fact that for $p\in \mathscr{P}(P_1)$ the number $(p-1)/2$ has at most two prime factors, for any integer $j\geq 1$ we have
\begin{align*}
|\mathcal{T}|&\leq P_1^{\eta j/50}\sum_{t\in \mathcal{T}} |P_1(1+it)|^{2j} \ll P_1^{\eta j/50}\left(\frac{T+(2P_1)^{j}}{P_1^{2j}}\right)\sum_{n\leq (2P_1)^j}\left|\sum_{\substack{n=(q_1-1)\cdots (q_j-1)\\ q_i\in \mathscr{P}(P_1)\, \forall i\in [j]}}1\right|^2\cdot (\log P_1^j)\\
&\ll j4^j((2j)!)^{2}P_1^{\eta j/50}(\log P_1)\frac{T+P_1^{j}}{P_1^j}.
\end{align*}
Choosing $j=\lceil (\log T)/(\log P_1)\rceil$, and using $j4^j((2j)!)^2\ll j^{5j}$ and $P_1^{j-1}\leq T\leq P_1^j$, we obtain
\begin{align*}
|\mathcal{T}|\ll \exp\left(5 \frac{\log T}{\log P_1}\log \log T\right)P_1^{\eta/50} T^{\eta/50}\ll X^{\eta/100+o(1)+5/B}\ll X^{1/100}   
\end{align*}
since $B>1000$.

Now, for some well-spaced $\mathcal{T}\subset \mathcal{U}$, we can bound
\begin{align*}
|\mathcal{I}_2|\ll \sum_{t\in \mathcal{T}}|P_1(1+it)||P_2(1+it)||M(1+it)||N(1+it)|,   
\end{align*}
and we know that $|\mathcal{T}|\ll X^{1/100}$.
We apply the pointwise bound for $|P_2(1+it)|$ from Corollary~\ref{corollary:p1bound}, the Cauchy--Schwarz inequality and the Hal\'asz--Montgomery inequality (see e.g.~\cite[Theorem 9.6]{ik}) to obtain
\begin{align*}
 &\sum_{t\in \mathcal{T}}|P_1(1+it)||P_2(1+it)||M(1+it)||N(1+it)|\\
 \ll& (\log X)^{-10k} \left(\sum_{t\in \mathcal{T}}|M(1+it)|^2\right)^{1/2} \left(\sum_{t\in \mathcal{T}}|N(1+it)|^2\right)^{1/2}\\
 \ll& (\log X)^{-10k+1}\left(1+\frac{|\mathcal{T}|T^{1/2}}{\min\{M,N\}}\right)^2\\
 \ll& (\log X)^{-10k+1},    
\end{align*}
where we used $M\geq X^{1/2}(\log X)^{-2C/3}/P_2\geq X^{2/5}$, say. Combining the bounds for $\mathcal{I}_1$ and $\mathcal{I}_2$, the estimate~\eqref{eq:I} follows, so the proof is now complete.
\end{proof}

\end{document}